\documentclass[11pt,reqno]{amsart}
\usepackage{amsmath,amssymb}
\usepackage[margin=1in]{geometry}
\usepackage{setspace}
\usepackage{tikz}
\usepackage[hypcap=false]{caption}
\usepackage{hyperref}
\usepackage{lineno}

\newtheorem{theorem}{Theorem}[section]
\newtheorem{lemma}[theorem]{Lemma}
\newtheorem{proposition}[theorem]{Proposition}
\newtheorem*{question}{Question}
\numberwithin{equation}{section}
\allowdisplaybreaks[4]
\begin{document}
\pagestyle{plain}
%\linenumbers

\title{Minimum $d$-degree thresholds for colour-biased\\
Hamilton $\ell$-cycles in hypergraphs}
\author[L.~Sun]{Lin Sun\texorpdfstring{\textsuperscript{*}}{}}
\thanks{\textsuperscript{*}\,%
	School of Mathematics, Qingdao University, Qingdao 266071, China.
	\texttt{sun.lin@qdu.edu.cn}.}
\begin{abstract}
We prove that, for $k\ge3$ and $1\le\ell\le d<k$, the
asymptotic minimum $d$-degree threshold for a Hamilton
$\ell$-cycle with linear colour discrepancy in red--blue
$k$-graphs coincides with the corresponding uncoloured
threshold. More precisely, let $\tau_{k,d,\ell}$ denote the
uncoloured threshold. For every $\alpha>0$ and all sufficiently
large $n$ with $(k-\ell)\mid n$, every red--blue $k$-graph $H$
on $n$ vertices with
$\delta_d(H)\ge(\tau_{k,d,\ell}+\alpha)\binom{n-d}{k-d}$
contains a Hamilton $\ell$-cycle with at least
$n/(2(k-\ell))+c_{k,\ell}\alpha n$ edges of one colour, where
$c_{k,\ell}>0$ depends only on $k$ and $\ell$.	
For loose Hamilton cycles, this answers a question of
Gishboliner, Glock and Sgueglia on the minimum codegree
threshold. % in the red--blue setting. 
It also confirms the
conjecture of Behague, Clemen, Hyde and Morrison that the
asymptotic relative minimum vertex-degree threshold for
colour-biased loose Hamilton cycles in $3$-graphs is $7/16$.
%In this case, the linear dependence on $\alpha$ is best possible up to a constant factor.

The two thresholds can differ when $d<\ell$. For Hamilton
$2$-cycles in $4$-graphs, we show that the uncoloured relative
minimum vertex-degree threshold is at most $3/5$, while the
red--blue threshold is at least $175/256$.	
\end{abstract}

\maketitle

\section{Introduction}

Given an edge-coloured graph, when can we find a spanning
subgraph in which one colour occurs substantially more often
than the others? In the red--blue setting, the colour
discrepancy of a subgraph $F$ is $|e_R(F)-e_B(F)|$, where
$e_R(F)$ and $e_B(F)$ count its red and blue edges. We call
a spanning subgraph on $n$ vertices \emph{colour-biased}
if it has at least $|E(F)|/2+\delta n$ edges of one colour
for some fixed $\delta>0$. Such questions belong to
discrepancy theory, whose origins include Weyl's work on
uniform distribution~\cite{Weyl}.

Early work of Erd\H{o}s and Spencer~\cite{ES} investigated
the discrepancy of cliques in edge-coloured complete graphs.
Erd\H{o}s, F{\"u}redi, Loebl and S{\'o}s~\cite{EFLS}
subsequently studied discrepancy in spanning copies of trees.
More recent work has considered how conditions on the host
graph force colour-biased spanning structures. In particular,
Balogh, Csaba, Jing and Pluh{\'a}r~\cite{BCJP} determined the
asymptotic minimum-degree threshold for a Hamilton cycle with
linear red--blue discrepancy. This threshold is $3n/4$,
exceeding the classical $n/2$ threshold for Hamiltonicity.
Freschi, Hyde, Lada and Treglown~\cite{FHLT} extended the
Hamilton cycle result to more colours, while Gishboliner,
Krivelevich and Michaeli~\cite{GKM} obtained further results
on the discrepancy of spanning trees and Hamilton cycles.

A $k$-uniform hypergraph $H$, or $k$-graph, is a hypergraph
whose edges all have size $k$. For $1\le d<k$, its minimum
$d$-degree is $\delta_d(H):=\min_{S\in\binom{V(H)}d}
|\{e\in E(H):S\subseteq e\}|$. The cases $d=1$ and $d=k-1$
are called the minimum vertex degree and the minimum codegree,
respectively.

Discrepancy questions for spanning structures in hypergraphs
have also received increasing attention. For perfect matchings,
Balogh, Treglown and Z{\'a}rate-Guer{\'e}n~\cite{BTZ} showed
that, for $2\le d<k$ and any fixed number of colours, the
asymptotic minimum $d$-degree threshold for a colour-biased
perfect matching coincides with the corresponding uncoloured
threshold. The minimum vertex-degree case was studied
independently by H{\`a}n et al.~\cite{HLM} and Lu, Ma and
Xie~\cite{LMX}. Their results characterise the threshold in terms
of the uncoloured perfect matching threshold and additional
obstructions arising from the edge-colouring.

For Hamilton cycles in hypergraphs, the answer depends on both
the degree condition and the type of cycle. For $1\leqslant
\ell<k$, we say that a $k$-graph is an \emph{$\ell$-cycle} if
there exists a cyclic ordering of its vertices such that every
edge consists of $k$ consecutive vertices and two consecutive
edges (in the natural order of the edges) share exactly $\ell$
vertices. A $k$-graph on $n$ vertices contains a Hamilton
$\ell$-cycle if it contains an $\ell$-cycle as a spanning
subhypergraph. The cases $\ell=1$ and $\ell=k-1$ are called
loose and tight Hamilton cycles, respectively.

For tight Hamilton cycles, the threshold behaves differently
for minimum codegree and minimum vertex degree. Gishboliner,
Glock and Sgueglia~\cite{GGS} showed that the asymptotic minimum
codegree threshold remains $n/2$ when linear colour discrepancy
is required. Their result holds for any fixed number of colours.
For minimum vertex degree in $3$-graphs, the uncoloured
threshold is $(5/9+o(1))\binom n2$~\cite{RRRSS}, whereas
Behague, Clemen, Hyde and Morrison~\cite{BCHM} showed that
the threshold for a colour-biased tight Hamilton cycle in the
red--blue setting is $(3/4+o(1))\binom n2$. In higher
uniformities, Deng, Tang and Yang~\cite{DengTangYang}
constructed red--blue $k$-graphs that contain tight Hamilton
cycles but in which every such cycle is balanced. The relative
minimum vertex degree of their examples tends to $1$ as $k$
grows.

The situation for loose Hamilton cycles is less clear. The
result of Gishboliner, Glock and Sgueglia also gives a
colour-biased loose Hamilton cycle under the same codegree
condition when $(k-1)\mid n$. For $k\ge3$, the resulting upper
bound of $n/2$ is above the uncoloured threshold of
$n/(2(k-1))$~\cite{HS,KKMO}. For minimum vertex degree in
$3$-graphs, Bu{\ss}, H{\`a}n and Schacht~\cite{BHS} determined
the asymptotic threshold $7/16$ for a loose Hamilton cycle,
and Han and Zhao~\cite{HZ} later determined the exact threshold.
Behague, Clemen, Hyde and Morrison~\cite[Conjecture~6.3]{BCHM}
asked whether, for every fixed degree surplus above $7/16$,
a red--blue $3$-graph of sufficiently large even order $n$
must contain a loose Hamilton cycle with at least
$(1/4+\delta)n$ edges of one colour for some $\delta>0$.
The conjecture for $3$-graphs leads to the following question.
The codegree and vertex-degree problems for loose Hamilton
cycles motivate the following question.
\begin{question}
For which triples $(k,d,\ell)$ does the asymptotic minimum
$d$-degree threshold for a colour-biased Hamilton $\ell$-cycle
in red--blue $k$-graphs coincide with the corresponding
uncoloured threshold?
\end{question}

To state our answer, for $k\ge3$ and $1\le d,\ell<k$, let
$\tau_{k,d,\ell}$ denote the infimum of all $\tau\in[0,1]$
with the following property: for every $\alpha>0$ and all
sufficiently large $n$ divisible by $k-\ell$, every $n$-vertex
$k$-graph $H$ with
$\delta_d(H)\ge(\tau+\alpha)\binom{n-d}{k-d}$
contains a Hamilton $\ell$-cycle. For convenience, we write
$\tau_{k,d}:=\tau_{k,d,1}$ for the uncoloured threshold for
loose Hamilton cycles. Let $\tau^{\mathrm{RB}}_{k,d,\ell}$
denote the analogous threshold for red--blue $k$-graphs,
where for each $\alpha>0$ the conclusion requires a Hamilton
$\ell$-cycle with at least $n/(2(k-\ell))+\delta n$ edges of
one colour for some $\delta>0$ independent of $H$ and $n$.

Our main result gives a quantitative answer for
$1\le\ell\le d<k$.

\begin{theorem}\label{thm:ell-d-degree}
Let $k\ge3$ and $1\le\ell\le d<k$. There exists $c_{k,\ell}>0$
such that for every $\alpha>0$ the following holds for all
sufficiently large $n$ with $(k-\ell)\mid n$. If a red--blue
$k$-graph $H$ on $n$ vertices satisfies
\[
 \delta_d(H)\ge(\tau_{k,d,\ell}+\alpha)\binom{n-d}{k-d},
\]
then $H$ contains a Hamilton $\ell$-cycle with at least
$n/(2(k-\ell))+c_{k,\ell}\alpha n$ edges of one colour.
\end{theorem}

In particular, $\tau^{\mathrm{RB}}_{k,d,\ell}=\tau_{k,d,\ell}$
throughout this range. The lower bound follows because the
existence of a colour-biased cycle requires a cycle in the
underlying $k$-graph. For $d<\ell$, the two thresholds need
not coincide; see Proposition~\ref{prop:vertex-degree-separation}.

\textbf{Loose Hamilton cycles.}
Taking $\ell=1$ gives $\tau^{\mathrm{RB}}_{k,d,1}=\tau_{k,d}$
for every $k\ge3$ and $1\le d<k$. For $d=k-1$, this answers a
question of Gishboliner, Glock and Sgueglia~\cite[Section~8]{GGS}
in the red--blue setting: the asymptotic minimum codegree
threshold for colour-biased loose Hamilton cycles is
$n/(2(k-1))$, the same as in the uncoloured setting.
In particular,
\[
 \tau^{\mathrm{RB}}_{3,1,1}=\tau_{3,1}=7/16,
\]
so the theorem confirms the conjecture of Behague, Clemen,
Hyde and Morrison for even $n$. It also applies when the
uncoloured threshold is known for other values of $(k,d)$.
For instance, for $k\ge4$, Bastos et al.~\cite{BastosEtAl} and Theorem~\ref{thm:ell-d-degree} give
\[
\tau^{\mathrm{RB}}_{k,k-2,1}= \tau_{k,k-2}=1-\left(1-\frac{1}{2(k-1)}\right)^2.
\]

\textbf{Hamilton $\ell$-cycles.}
Write $q=k-\ell$ and $\lambda_{k,\ell}=1/(q\lceil k/q\rceil)$.
When $q\nmid k$, the minimum codegree threshold is
$\tau_{k,k-1,\ell}=\lambda_{k,\ell}$ by K{\"u}hn, Mycroft
and Osthus~\cite{KMOell}. For $\ell<k/2$, the asymptotic
formula is due to H{\`a}n and Schacht~\cite{HS}, and the
exact threshold in this range is due to Han and Zhao~\cite{HZcodegree}.
Lang and Sanhueza-Matamala~\cite[Theorem~1.2]{LooseHamiltonicity}
determined the minimum $(k-2)$-degree threshold in this range.
It is $1-(1-\lambda_{k,\ell})^2$ when $\ell\le k-3$. For odd
$k$ and $\ell=k-2$, it is
$\max\{1/4,1-(1-\lambda_{k,\ell})^2\}$.
Theorem~\ref{thm:ell-d-degree} gives the same values for
colour bias. For example,
\[
 \tau^{\mathrm{RB}}_{5,3,3}=11/36,\qquad
 \tau^{\mathrm{RB}}_{5,4,3}=1/6,\qquad
 \tau^{\mathrm{RB}}_{7,5,4}=17/81,\qquad
 \tau^{\mathrm{RB}}_{7,5,5}=1/4.
\]
For $k=5$ and $d=\ell=2$, the theorem gives the same
colour-bias threshold as the uncoloured value $91/216$ of
Han, Sun and Wang~\cite{HSWHamilton}.

When $q\mid k$, both thresholds equal $1/2$ for every
$\ell\le d<k$. The uncoloured threshold also follows from
the grouping result of Lang and Sanhueza-Matamala%
~\cite[Theorem~1.6 and Corollary~1.7]{LooseHamiltonicity}.
For tight cycles, the colour-bias threshold was determined
by Gishboliner, Glock and Sgueglia~\cite{GGS}.
Theorem~\ref{thm:ell-d-degree} gives a surplus linear in the
degree margin and also covers the larger block sizes.
For example,
\[
 \tau^{\mathrm{RB}}_{4,2,2}=
 \tau^{\mathrm{RB}}_{4,3,2}=
 \tau^{\mathrm{RB}}_{6,4,4}=1/2.
\]

We extend the construction of Behague, Clemen, Hyde and
Morrison~\cite[Section~6]{BCHM} to the full range $q\nmid k$.
It gives examples attaining the space-barrier value in which
every Hamilton $\ell$-cycle is colour-balanced.

\begin{proposition}[A coloured space barrier]\label{prop:sharpness}
Let $k\ge3$ and $1\le\ell,d<k$. Put $q=k-\ell$ and
$h=\lceil k/q\rceil$, and suppose $q\nmid k$ and $2qh\mid n$.
For $m=n/(qh)$ and each integer $a$ with $m\le a\le n/2$,
there is a red--blue $k$-graph $H$ on $n$ vertices with
\[
 \delta_d(H)=\binom{n-d}{k-d}-\binom{n-a-d}{k-d}
\]
that contains a Hamilton $\ell$-cycle. Every Hamilton
$\ell$-cycle in $H$ has at most $h\lceil a/2\rceil$ edges
of either colour. For $a=m$, all such cycles are colour-balanced.
\end{proposition}

\begin{proof}
Partition the vertices into $A$ and $B$ with $|A|=a$.
Take all $k$-sets meeting $A$. Split $A$ into $A_R,A_B$
whose sizes differ by at most one. Colour an edge red if it
meets $A_R$, and blue otherwise. The minimum $d$-degree is
attained by a $d$-set disjoint from $A$. Its absent extensions
use only vertices of $B$, which gives the formula.

To construct a Hamilton $\ell$-cycle, arrange the vertices
in $n/q$ successive blocks of size $q$. Place a vertex of
$A$ first in every $h$th block, and fill the remaining
positions arbitrarily. Each $k$-window starting at the first
position of a block contains the first positions of $h$
successive blocks, since $(h-1)q<k<hq$. It therefore meets
$A$. These windows form a Hamilton $\ell$-cycle.

Every vertex of a Hamilton $\ell$-cycle lies in at most $h$
cycle edges. Every red edge meets $A_R$ and every blue edge
meets $A_B$, so the number of edges of either colour is at
most $h\lceil a/2\rceil$. When $a=m$, this bound is $n/(2q)$
for each colour, since $m$ is even and the cycle has $n/q$ edges.
\end{proof}

For $a=m$, the relative minimum $d$-degree tends to
$1-(1-\lambda_{k,\ell})^{k-d}$. Increasing $a$ to
$m+\lceil C\alpha n\rceil$, for sufficiently large fixed
$C$, raises the relative degree above this value by at least
$\alpha$ for all sufficiently small fixed $\alpha>0$ and
large $n$. This follows from the positive derivative of
$1-(1-x)^{k-d}$ at $x=\lambda_{k,\ell}$. The colour surplus
in each cycle is still at most $O_{k,d,\ell}(\alpha n)$.
Thus the linear order in Theorem~\ref{thm:ell-d-degree} is
sharp whenever $q\nmid k$ and the uncoloured threshold equals
this space-barrier value. This includes the minimum
vertex-degree threshold $7/16$ for loose Hamilton cycles
in $3$-graphs. We also give sharp examples for the linear
order at $(k,d,\ell)=(4,2,2)$ and $(4,3,2)$ in
Section~\ref{sec:low-overlap}.

For $d<\ell$, the thresholds can differ beyond the tight case.
We show this for Hamilton $2$-cycles in $4$-graphs.

\begin{proposition}\label{prop:vertex-degree-separation}
The asymptotic minimum vertex-degree thresholds for
Hamilton $2$-cycles in $4$-graphs satisfy
\[
 \frac{37}{64}\le\tau_{4,1,2}\le\frac35<
 \frac{175}{256}\le\tau^{\mathrm{RB}}_{4,1,2}.
\]
\end{proposition}

\textbf{Organization.}
In Section~\ref{sec:preliminaries}, we introduce the notation
and outline the proof of Theorem~\ref{thm:ell-d-degree}.
In Section~\ref{sec:path-exchanges}, we construct bounded
exchanges for the relevant overlap ranges.
In Section~\ref{sec:completion-tools}, we establish the
grouping, connecting and absorbing lemmas.
In Section~\ref{sec:low-overlap}, we complete the proof by
packing exchanges and treating the remaining divisible case
by grouping.
In Section~\ref{sec:vertex-degree4}, we prove
Proposition~\ref{prop:vertex-degree-separation} and give
further bounds when $d<\ell$. Finally, in Section~\ref{sec:concluding-remarks}, we extend the main result to every fixed number of colours.

\section{Proof outline and preliminaries}\label{sec:preliminaries}

We explain how the proof controls the colours while completing
a prescribed path to a Hamilton cycle. We then give the notation,
sampling estimate and blow-up lemma used in the exchange and
connection arguments.

\subsection{Outline of the proof}

We use the absorbing method to complete a prescribed
$\ell$-path $P$ to a Hamilton $\ell$-cycle. To control the
red edge count, we look for \emph{exchanges}: pairs of
$\ell$-paths with the same vertex set and the same two
disjoint ordered ends, whose red edge counts differ.

Write $q=k-\ell$, $\tau=\tau_{k,d,\ell}$ and
$\bar\delta_d(H)=\delta_d(H)/\binom{|V(H)|-d}{k-d}$.
The following proposition separates the choice of $P$
from its completion. Its hypotheses apply at all
sufficiently large orders, since we use them after
deleting vertices.

\begin{proposition}[Reduction to connections, absorption and exchanges]
\label{prop:main-reduction}
Fix $k\ge3$ and $1\le\ell\le d<k$. Suppose there are
constants $D,s_0$ depending only on $k,\ell$ with the
following properties for every $\zeta>0$.
\begin{enumerate}
 \item[\textup{(i)}] \textit{Connections.}
 In every sufficiently large $k$-graph $H$ with
 $\bar\delta_d(H)\ge\tau+\zeta$, any two disjoint ordered
 $\ell$-sets can be joined by an $\ell$-path on at most
 $D$ vertices.
 \item[\textup{(ii)}] \textit{Absorption.}
 For each $\gamma>0$ there is $\beta>0$ such that every
 sufficiently large $n$-vertex $k$-graph $H$ with
 $\bar\delta_d(H)\ge\tau+\zeta$ contains an $\ell$-path
 $P_0$ on at most $\gamma n$ vertices with disjoint ordered
 ends. For every $U\subseteq V(H)\setminus V(P_0)$ with
 $|U|\le\beta n$ and $q\mid |U|$, there is an $\ell$-path
 on $V(P_0)\cup U$ with the same ordered ends as $P_0$.
 \item[\textup{(iii)}] \textit{Exchanges or a sparse colour.}
 For every $\lambda>0$, every sufficiently large red--blue
 $n$-vertex $k$-graph $H$ with $\bar\delta_d(H)\ge\tau+\zeta$
 contains an exchange on at most $s_0$ vertices or has
 at most $\lambda n^k$ edges of one colour.
\end{enumerate}
Then the conclusion of Theorem~\ref{thm:ell-d-degree}
holds for this triple $(k,d,\ell)$.
\end{proposition}

Properties (i) and (ii) let us complete a prescribed short
path to a Hamilton $\ell$-cycle. We construct $P$ by
greedily selecting vertex-disjoint exchanges and joining their
versions with more red edges. The bounded sizes of the
exchanges and joins allow us to aim for $m$ proportional
to $\alpha n$ while retaining a positive degree margin.
If we reach $m$, switching all the exchanges after
completing $P$ changes the red edge count by at least $m$,
so one of the two cycles has colour surplus at least
$m/2$. If we stop early, (iii) gives a sparse colour
outside $P$, and we cover most remaining vertices by
paths in the other colour during completion.

In the first three ranges below, Section~\ref{sec:completion-tools}
supplies (i) and (ii), and Section~\ref{sec:path-exchanges}
gives (iii).
Section~\ref{sec:low-overlap} proves the reduction and treats
the remaining case by grouping.
\begin{center}
\begin{tabular}{@{}l@{\qquad}p{.67\linewidth}@{}}
 Range & Argument \\
 $q\nmid k$ & Exchanges in two complete partite subgraphs. \\
 $k=2q$ & Exchanges in the graph on $q$-sets. \\
 $q=1$ & Tight exchanges from near-alternating grids. \\
 $q\mid k$, $q>1$, $k/q\ge3$ &
 Quotient by $q$-sets and apply the tight case.
\end{tabular}
\end{center}

\subsection{Notation}

For an integer $n\ge1$, write $[n]=\{1,\ldots,n\}$.
For a set $X$, write $\binom Xr$ for its $r$-element subsets.
Write $|H|=|V(H)|$ and $H-Z=H[V(H)\setminus Z]$.
Let $d_H(S)$ be the number of edges containing $S$, and write
$d_H(v)$ when $S=\{v\}$.

Given pairwise disjoint sets $V_1,\ldots,V_k$, a $k$-set is
\emph{crossing} with respect to $(V_1,\ldots,V_k)$ if it
contains exactly one vertex from each $V_i$. A blow-up of
$H$ replaces each vertex by a class of clones and each edge
by all crossing edges on the corresponding classes. Each
crossing edge inherits the colour of the original edge.

For $1\le\ell<k$, put $q=k-\ell$. We say that a $k$-graph $P$
is an \emph{$\ell$-path} of length $L$ if its vertices admit a
linear ordering $v_1,\ldots,v_{qL+\ell}$ such that its edges
are precisely the blocks of $k$ consecutive vertices
$\{v_{iq+1},\ldots,v_{iq+k}\}$, $0\le i<L$. Thus consecutive
edges share exactly $\ell$ vertices. The first and last
$\ell$ vertices, in the given order, are the \emph{ordered ends}
of $P$. When $\ell=1$, we call $P$ a loose path.

For an edge $e$ of a red--blue $k$-graph, define
\[
 c(e):=
 \begin{cases}
  1,&\text{if $e$ is red},\\
  -1,&\text{if $e$ is blue}.
 \end{cases}
\]
For a set of edges $E$, define its colour sum by
$c(E):=\sum_{e\in E}c(e)$. For a subhypergraph or a family
of paths $F$, let $E_R(F)$ and $E_B(F)$ denote its sets of
red and blue edges, respectively, and write
$e_R(F):=|E_R(F)|$, $e_B(F):=|E_B(F)|$ and
\[
 c(F):=c(E(F))=e_R(F)-e_B(F).
\]
Its colour discrepancy is $|c(F)|$.

We write $\alpha\ll\beta\ll\gamma$ to mean that we can
choose positive constants $\alpha,\beta,\gamma$ from right
to left. More precisely, there are two monotone functions
$f$ and $g$ such that, given $\gamma$, whenever
$\beta\le f(\gamma)$ and $\alpha\le g(\beta)$, the subsequent
statements hold. Hierarchies with more constants are defined
analogously.

\subsection{Sampling and blow-ups}

We use sampling to inherit degree and colour densities in
small blocks and to choose the reservoir. To realise
exchanges and short connections, we use the fact that many
copies of a fixed pattern guarantee a blow-up in the host.
If $T$ is a uniformly chosen $t$-subset of $W$,
$\mathcal A\subseteq\binom Wr$, and
$X=|\mathcal A\cap\binom Tr|$, then
\[
 \mathbb EX=\frac{|\mathcal A|}{\binom{|W|}{r}}\binom tr.
\]
For each $\varepsilon>0$, exposing the vertices of $T$ in
order gives
\begin{equation}\label{eq:sampling-concentration}
 \Pr\left(|X-\mathbb EX|\ge\varepsilon\binom tr\right)
 \le2e^{-ct},
\end{equation}
where $c>0$ depends only on $r,\varepsilon$. Indeed, two
choices for the next vertex can be coupled by a swap of
those vertices in the remaining order. The resulting samples
differ by at most one vertex replacement, so the increments
of the exposure martingale are at most $2\binom{t-1}{r-1}$
in absolute value. The estimate follows from Azuma--Hoeffding.

\begin{lemma}[Degree inheritance]\label{lem:inherit-degree}
Fix $k,d$ with $1\le d<k$, $u\in[0,1)$, $\nu>0$ and an
integer $f\ge0$. For sufficiently large $t$ and then
sufficiently large $n$, let $H$ be an $n$-vertex $k$-graph
with $\bar\delta_d(H)\ge u+\nu$. If $T$ is a uniformly chosen
$t$-set containing a prescribed set $A$ and avoiding a
disjoint set $Z$, where $|A|+|Z|\le f$, then
\[
 \Pr\bigl(\bar\delta_d(H[T])\ge u+\nu/2\bigr)\ge1-e^{-ct}
\]
for some constant $c>0$.
\end{lemma}

\begin{proof}
Write $r=k-d$. Place the vertices of $A$ first and sample
the other positions without replacement from
$V(H)\setminus(A\cup Z)$. Fix $d$ positions and condition
on their vertices $S$. The remaining random positions form
a uniform $t'$-subset of $V(H)\setminus(A\cup Z\cup S)$,
where $t-d-f\le t'\le t-d$. The at most $f$ vertices in
$(A\cup Z)\setminus S$ each rule out at most
$\binom{n-d-1}{r-1}$ extensions of $S$. Thus the extension
density on the remaining ground set is at least $u+3\nu/4$
for large $n$.

The expected number in the sample is at least
$(u+3\nu/4)\binom{t'}r$, which exceeds
$(u+\nu/2)\binom{t-d}r$ by a fixed positive multiple of
$\binom{t'}r$ once $t$ is large. By
\eqref{eq:sampling-concentration}, the degree bound fails
at these positions with exponentially small probability,
uniformly in their vertices. A union bound over the
$\binom td$ choices of positions gives the result.
\end{proof}

\begin{lemma}[Realising a fixed pattern]\label{lem:pattern-blowup}
Let a fixed $k$-graph pattern have $b$ free labels and
possibly some roots, whose vertices are prescribed. Fix
$c>0$ and a positive integer $M$. For all sufficiently
large $n$, if an $n$-vertex $k$-graph admits at least
$cn^b$ injective realisations of the pattern respecting
the prescribed roots, then it contains a blow-up with $M$
vertices for each free label and the same roots. The same
conclusion holds when the edges of the pattern have
prescribed colours.
\end{lemma}

\begin{proof}
Represent each realisation by the ordered $b$-tuple of its
free vertices. Assign non-root vertices independently to
$b$ parts, retaining tuples whose entries are in their
prescribed parts. Some assignment retains a positive
proportion of the tuples. By Erd\H{o}s's complete partite
subgraph theorem~\cite{ErdosPartite}, their $b$-partite
$b$-graph contains a complete subgraph with $M$ vertices in
each part. Every choice from its parts is a realisation, so
the indicated vertices and roots form the required blow-up.
\end{proof}

\section{Path exchanges}\label{sec:path-exchanges}

We verify the exchange alternative in
Proposition~\ref{prop:main-reduction}. When $q\nmid k$, we
construct an exchange in two complete partite subgraphs and
show that both subgraphs can be found when the two colours
are dense. At half overlap, comparing short paths shows that
in the absence of a bounded exchange all edges outside an
exceptional set of at most one vertex have the same colour.
For tight paths, we compare the rows and columns of a
near-alternating grid.

\subsection{A path exchange when \texorpdfstring{$q\nmid k$}{q does not divide k}}

Take a red and a blue complete $k$-partite subgraph with
$\ell$ common parts. We construct two segment lengths and
interchange which colour uses the longer segment, keeping
the vertex set and ordered ends fixed.

\begin{lemma}[A path exchange in a blow-up]\label{lem:ell-gadget}
For fixed $k,\ell$ with $q\nmid k$, there are integers $L,K$
with the following property. Suppose a red and a blue complete
$k$-partite subgraph share exactly $\ell$ parts, with all
other parts disjoint and each part of size at least $K$.
Their union contains a path exchange whose two paths have
length $L$.
\end{lemma}

\begin{proof}
Write $k=aq+r$ with $1\le r<q$. Label the parts for either
colour by $0,\ldots,k-1$, with labels $0,\ldots,\ell-1$
common to both colours and the last $q$ labels exclusive.
A word whose $k$-windows at step $q$ are permutations of
the labels gives an $\ell$-path by using fresh vertices
for the positions of the word.

First repeat the whole list $0,\ldots,k-1$ periodically
and take its first $qk+\ell$ positions. The path has $k$
edges. It starts and ends with the ordered list of common
labels and uses $q$ vertices from each exclusive part.

For a second word, place each label $i$ of the original
list in the list for the residue $i\bmod q$. At the positions
of each residue, cycle through its own list in increasing
order. The lists for the first $r$ residues have size $a+1$
and the others size $a$. Each $k$-window starting at a
multiple of $q$ therefore contains all labels. Take $a(a+1)$
steps, so the first and last ordered $\ell$-tuples of labels
are the common labels in their original order. Each residue
list contains one of the last $q$ labels, which is its
exclusive label. The appended positions include exactly
$a(a+1)$ in each residue, so this label occurs $a$ times
in a list of size $a+1$, and $a+1$ times in a list of size
$a$. Put
\[
 F=ra+(q-r)(a+1)=q(a+1)-r.
\]
Concatenate the $q$ cyclic relabellings of this second word
on the exclusive labels, identifying consecutive common
ends. The result uses $F$ vertices from each exclusive part.

Repeat the first path $F$ times and the concatenated second
path $q$ times. Both use $qF$ vertices per exclusive part.
Their lengths are $kF$ and $q^2a(a+1)$, and their difference
is $kF-q^2a(a+1)=r(q-r)>0$.

Fix three disjoint ordered transversals $X,Y,Z$ of the common
parts. In one version use the long red path from $X$ to $Y$
and the short blue path from $Y$ to $Z$. In the other version
use the short red path and the long blue path with the same
respective ends. Each exclusive part supplies the same
number of vertices. In a common part the number is the sum
of the long and short requirements minus the shared vertex
of $Y$. Thus we can use a fixed vertex set in each part
with $X,Y,Z$ as prescribed in both versions. The red counts
differ by $r(q-r)$, as required.
\end{proof}

Figure~\ref{fig:path-exchange} shows a small exchange for
$k=3$ and $\ell=1$. Both paths run from $a_0$ to $a_2$ via
$a_1$, with red and blue segment lengths $(5,4)$ in $P^+$
and $(4,5)$ in $P^-$.

\par\medskip
\noindent\begin{minipage}{\linewidth}
	\centering
	\begin{tikzpicture}[
		x=1.13cm,
		y=1cm,
		every node/.style={inner sep=0pt,font=\small},
		red edge/.style={draw=red!72!black,fill=red!8,line width=.6pt},
		blue edge/.style={draw=blue!68!black,fill=blue!7,line width=.6pt}
		]
		\def\drawedges#1#2{%
			\foreach \j/\v in {#2}{%
				\path[#1] (\j,0) -- ({\j+.5},.66) -- ({\j+1},0) -- cycle;
				\fill ({\j+.5},.66) circle (1.35pt);
				\node[above=3pt] at ({\j+.5},.66) {$\v$};
			}%
		}
		\def\drawvertices#1{%
			\foreach \j/\v in {#1}{%
				\fill (\j,0) circle (1.55pt);
				\node[below=4pt] at (\j,0) {$\v$};
			}%
		}
		
		\begin{scope}
			\node[anchor=east] at (-.38,.28) {$P^+$};
		%	\node[text=red!72!black] at (2.5,1.18) {5 red edges};
		%	\node[text=blue!68!black] at (7,1.18) {4 blue edges};
			\drawedges{red edge}{0/b_2'',1/u_1,2/u_2,3/u_3,4/b_1''}
			\drawedges{blue edge}{5/d_2',6/d_2'',7/d_1',8/d_1''}
			\drawvertices{0/a_0,1/b_1,2/b_2,3/b_1',4/b_2',
				5/a_1,6/d_1,7/w,8/d_2,9/a_2}
		\end{scope}
		
		\begin{scope}[yshift=-1.85cm]
			\node[anchor=east] at (-.38,.28) {$P^-$};
		%	\node[text=red!72!black] at (2,1.18) {4 red edges};
		%	\node[text=blue!68!black] at (6.5,1.18) {5 blue edges};
			\drawedges{red edge}{0/b_2',1/b_2'',2/b_1',3/b_1''}
			\drawedges{blue edge}{4/d_2'',5/u_1,6/u_2,7/u_3,8/d_1''}
			\drawvertices{0/a_0,1/b_1,2/w,3/b_2,4/a_1,
				5/d_1,6/d_2,7/d_1',8/d_2',9/a_2}
		\end{scope}
	\end{tikzpicture}
	
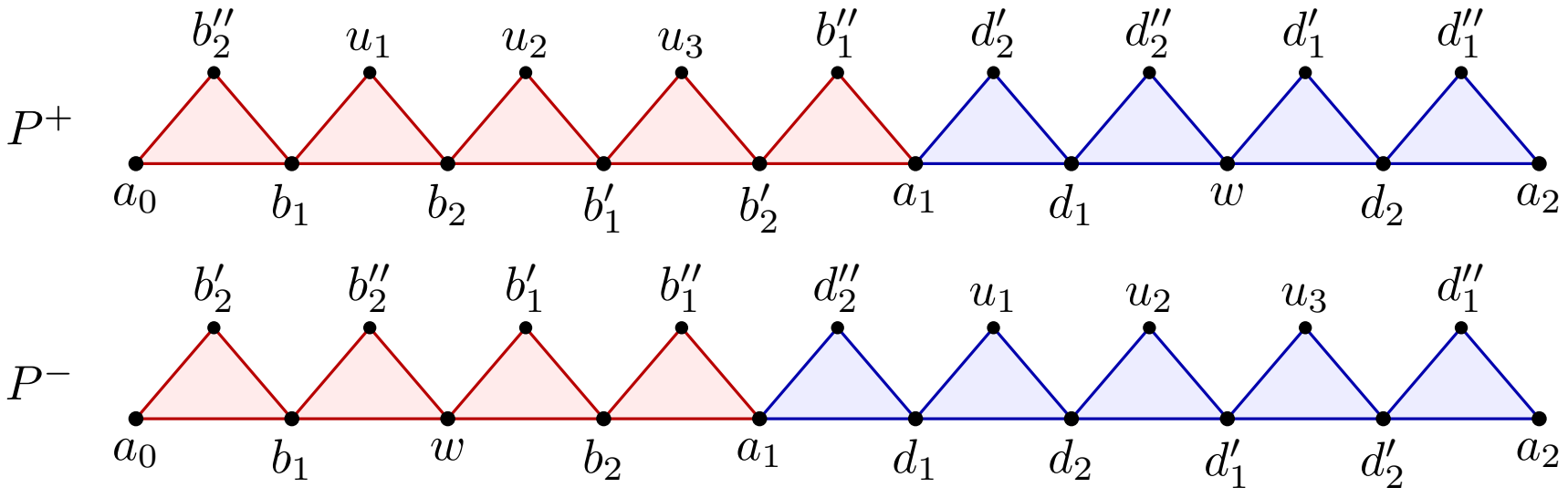
\captionof{figure}{A path exchange for $k=3$ and $\ell=1$.
		Each triangle represents one edge. The vertices
		$a_0,a_1,a_2,u_1,u_2,u_3,w$ lie in the common part.
		The vertices $b_i,b_i',b_i''$ lie in the red-only part $B_i$,
		and $d_i,d_i',d_i''$ lie in the blue-only part $D_i$.}
	\label{fig:path-exchange}
\end{minipage}\par\medskip

\subsection{Finding exchanges when both colours are dense}

To find the two subgraphs in Lemma~\ref{lem:ell-gadget}, we
first count $\ell$-sets with many extensions of both colours.
These give many red--blue edge pairs meeting in exactly $\ell$
vertices, so we can take a blow-up of the two-edge pattern.

\begin{lemma}[Sets with extensions of both colours]\label{lem:mixed-sets}
Fix $1\le j\le a<r$ and $c>0$, with $c>2^{-(r-j)}$ when
$a=j$. For every $\lambda>0$ there exists $\eta>0$ such
that the following holds for all sufficiently large $n$.
Let $G$ be a red--blue $r$-graph on $n$ vertices with
$\delta_a(G)\ge c\binom{n-a}{r-a}$. If $G$ has at least
$\lambda n^r$ edges of each colour, then at least $\eta n^j$
of its $j$-sets lie in at least $\eta n^{r-j}$ edges of each
colour.
\end{lemma}

\begin{proof}
We induct on $j$. First let $j=1$, and choose $\eta>0$
sufficiently small in terms of $c,\lambda,r$ and, when
$a=1$, of $c-2^{-(r-1)}$. The relative degree of a vertex
is the average relative degree of its $a$-set supersets,
since each edge through it is counted $\binom{r-1}{a-1}$
times. In particular, each vertex lies in at least
$c\binom{n-1}{r-1}$ edges. Let $M$ consist of the vertices
with degree at least $\eta n^{r-1}$ in both colours. Suppose
$|M|<\eta n$. Partition the other vertices into $X$, those
of small blue degree, and $Y$, those of small red degree.
The total vertex degree ensures that they fall into exactly
one class. Exchange colours if necessary so that $|X|\le|Y|$.

The red edges meeting $X\cup M$ number at most
$(|X|+|M|)n^{r-1}$, and the red edges entirely in $Y$
number at most $\eta n^r$. The bound on the total number
of red edges gives $|X|\ge(\lambda-2\eta)n$. Counting blue
edges gives the same lower bound on $|Y|$. On the other
hand, an edge crossing from $X$ to its complement contains
a vertex of small degree in its colour, or a vertex of $M$.
There are at most $3\eta n^r$ such edges.

If $a\ge2$, there are $\Omega_{r,\lambda}(n^a)$ $a$-sets
meeting both $X$ and $Y$. Summing their degrees, each crossing
edge is counted at most $\binom ra$ times, so at least a fixed
positive proportion of all $r$-sets are crossing edges.
If $a=1$, each vertex of $X$ lies in at least
\[
 c\binom{n-1}{r-1}-\binom{\lfloor n/2\rfloor}{r-1}
\]
crossing edges. Since $c>2^{-(r-1)}$, this again gives a
fixed positive proportion of crossing edges. Choosing
$\eta$ small makes both cases contradict the upper bound.

For $j\ge2$, the case $j=1$ gives linearly many vertices
whose links have positive density in both colours. Such a
link is an $(r-1)$-graph with relative minimum $(a-1)$-degree
at least $c$. The condition on $c$ is preserved, since
$a-1=j-1$ exactly when $a=j$, and $(r-1)-(j-1)=r-j$.
Apply induction in each such link to find
$\Omega(n^{j-1})$ sets of size $j-1$ with $\Omega(n^{r-j})$
extensions of each colour. Adjoining the link vertex preserves
all these extensions and counts each resulting $j$-set at
most $j$ times.
\end{proof}

\begin{lemma}[Few edges of one colour in the absence of exchanges]
\label{cor:sparse-colour}
Fix $k,d,\ell$ with $q\nmid k$ and $1\le\ell\le d<k$.
Let $c,\lambda>0$, and suppose $c>2^{-q}$ when $d=\ell$.
For all sufficiently large $n$, if a red--blue $k$-graph $G$
on $n$ vertices satisfies $\delta_d(G)\ge c\binom{n-d}{k-d}$
and does not contain the configuration in Lemma~\ref{lem:ell-gadget},
then one colour has fewer than $\lambda n^k$ edges.
\end{lemma}

\begin{proof}
Suppose that each colour has at least $\lambda n^k$ edges.
By Lemma~\ref{lem:mixed-sets}, at least $\eta n^\ell$ sets
$S$ of size $\ell$ lie in at least $\eta n^q$ edges of
each colour, where $q=k-\ell$.

Fix such an $S$ and a red edge $e$ containing it. At most
$q\binom n{q-1}=o(n^q)$ blue edges containing $S$ also meet
$e\setminus S$. Thus at least $(\eta-o(1))n^q$ blue edges
meet $e$ exactly in $S$. Counting over the choices of $S$
and $e$, we obtain at least $(\eta^3-o(1))n^{2k-\ell}$
red--blue edge pairs whose intersection has size $\ell$.
Each pair determines $S$ and gives a realisation of the
two-edge pattern. Lemma~\ref{lem:pattern-blowup} yields a
blow-up with $K$ vertices per part, as required in
Lemma~\ref{lem:ell-gadget}.
\end{proof}

\subsection{Exchanges at half overlap}

When $k=2q$, a $q$-path is a sequence of disjoint $q$-sets
whose successive unions are edges. By comparing different
sequences on the same vertices with the same ends, we show
that in the absence of short exchanges the colour of an
edge is determined by weights on its vertices.

\begin{lemma}[Bounded exchanges for half overlap]\label{lem:half-exchange}
Fix $q\ge2$ and $\varepsilon>0$. For all sufficiently large
$N$, every red--blue $2q$-graph $H$ with
$\bar\delta_q(H)\ge1/2+\varepsilon$ has a path exchange on
at most $8q$ vertices, or all edges avoiding a set of at
most one vertex have the same colour.
\end{lemma}
\begin{proof}
	Let $G$ be the graph on the $q$-sets of $V(H)$, with $AB$
	an edge if $A,B$ are disjoint and $A\cup B\in E(H)$. Write
	$\chi(A,B)=1$ for red edges and $0$ for blue edges. For large
	$N$, the minimum degree of $G$ is at least
	$(1/2+\varepsilon/2)\binom Nq$. Thus any two blocks have a
	common neighbour avoiding any prescribed bounded set of
	vertices of $H$. We use this to choose fresh blocks throughout.
	
	Suppose there is no exchange on at most $8q$ vertices.
	Then two paths in $G$ on at most eight pairwise disjoint
	blocks have the same red count whenever they have the same
	underlying vertex set and the same end blocks: their ends can
	be ordered identically in the corresponding $q$-paths of $H$.
	
	For disjoint blocks $A,B$, put
	$\Delta(A,B)=\chi(A,X)-\chi(B,X)$ at a common neighbour $X$.
	This is independent of $X$. Indeed, for disjoint common
	neighbours $X,Y$, take a fresh common neighbour $J$ of $X,Y$
	and compare
$ 	(A,X,J,Y,B) $ and $ (A,Y,J,X,B). $
	Cancelling the middle edges gives the same difference at
	$X$ and $Y$. If $X,Y$ meet, compare each with a third,
	fresh common neighbour of $A,B$.
	
	For pairwise disjoint $A,B,C$, choose fresh common neighbours
	$X,Y,Z$ of $(A,B),(B,C),(C,A)$, respectively. Take fresh
	common neighbours $K$ of $X,C$ and $L$ of $Z,B$. Comparing
	\[
	(A,X,K,C,Z,L,B,Y)\qquad\text{and}\qquad(A,Z,L,B,X,K,C,Y)
	\]
	gives $\Delta(A,B)+\Delta(B,C)+\Delta(C,A)=0$.
	Fix a block $Q_0$ and define
	$w(A)=\Delta(A,T)+\Delta(T,Q_0)$ for any $T$ disjoint
	from $A\cup Q_0$. The triangle identity shows that this is
	independent of $T$, by comparing two choices with a fresh
	block. Taking the same $T$ for disjoint $A,B$ then gives
	$\Delta(A,B)=w(A)-w(B)$.
	
	If $X$ is a common neighbour of any $A,B$, choose a neighbour
	$T$ of $X$ disjoint from $A\cup B$. Subtracting
	$\Delta(A,T)$ and $\Delta(B,T)$ at $X$ gives
	\begin{equation}\label{eq:half-local-difference}
		\chi(A,X)-\chi(B,X)=w(A)-w(B).
	\end{equation}
	In particular, any two block weights differ by an integer
	of absolute value at most one.
	
	Fix distinct vertices $x,y$ and disjoint $(q-1)$-sets $U,V$
	avoiding them. Put $A=U\cup\{x\}$ and $B=V\cup\{y\}$, and
	let $A',B'$ be obtained by swapping $x,y$. Choose fresh
	common neighbours $S,I$ of $A,A'$ and $J,T$ of $B,B'$,
	and a fresh common neighbour $W$ of $I,J$. Compare
	\[
	(S,A,I,W,J,B,T)\qquad\text{and}\qquad(S,A',I,W,J,B',T).
	\]
	By \eqref{eq:half-local-difference}, their red counts differ
	by $2(w(A)-w(A')+w(B)-w(B'))$, so this is zero. Consequently
	$w(U\cup\{x\})-w(U\cup\{y\})$ is independent of $U$;
	if two choices meet, compare both with a disjoint one.
	
	Fix a vertex $x_0$ and let $g(x)$ be this difference for
	$(x,x_0)$, with $g(x_0)=0$. Evaluating the differences using
	the same $(q-1)$-set shows that replacing $y$ by $x$ in any
	block changes its weight by $g(x)-g(y)$. Hence the $g$-values
	are either all equal or take two consecutive integer values.
	If both values occurred at least twice, we could keep
	$q-2$ vertices fixed and replace two vertices of the lower
	value by two of the higher value. This would raise the
	block's weight by two, which is impossible.
	Therefore there is a set $Z_*$ of at most one vertex outside
	which all $g$-values agree.
	
	By single-vertex replacements, all blocks avoiding $Z_*$
	have the same weight. They induce a connected subgraph of
	$G$, since any two have a common neighbour avoiding $Z_*$.
	By \eqref{eq:half-local-difference}, incident edges in this
	subgraph have the same colour, so all edges of $H$ avoiding
	$Z_*$ have the same colour.
\end{proof}

\subsection{Exchanges for tight paths}

For tight paths we arrange a common walk through the rows
and columns of a near-alternating grid. Repeating the rows
in one path and the columns in the other gives the colour
difference. Lemma~\ref{lem:tight-walk}, proved with the
connection tools in Section~\ref{subsec:connecting-prescribed},
supplies the common walk.

\begin{lemma}[A bounded exchange for tight paths]\label{lem:tight-exchange}
For every $k\ge3$ there is $s_0=s_0(k)$ such that for every
$\varepsilon,\lambda>0$ the following holds for all sufficiently
large $n$. A red--blue $k$-graph $H$ on $n$ vertices with
$\bar\delta_{k-1}(H)\ge1/2+\varepsilon$ and at least
$\lambda n^k$ edges of each colour contains a tight path
exchange on at most $s_0$ vertices.
\end{lemma}

\begin{proof}
	By Lemma~\ref{lem:inherit-degree} and
	\eqref{eq:sampling-concentration}, for sufficiently large
	fixed $m$, at least half of the $m$-sets inherit a fixed
	positive codegree margin above $1/2$ and a fixed positive
	density in each colour. In each such sample, the grid lemma
	of Gishboliner, Glock and Sgueglia~\cite[Lemma~4.1]{GGS}
	gives a $k$-by-$k$ grid with at least $k-1$ red rows and at
	most one red column, after transposing if necessary.
	Lemma~\ref{lem:tight-walk} gives a bounded tight walk through
	its rows and columns in their array orders. Thus some fixed
	coloured pattern on $b$ vertices occurs in a positive
	fraction of all $m$-sets. Each copy lies in
	$\binom{n-b}{m-b}$ $m$-sets, so there are $\Omega(n^b)$ copies.
	Apply Lemma~\ref{lem:pattern-blowup} to obtain a sufficiently
	large blow-up of this pattern.

At a visit of the common walk to an ordered edge $E$,
appending the full word of $E$ adds $k$ windows of its colour
and returns to the same ordered suffix. In the first version
do this once at each row, and in the second do it once at
each column. Append a copy of the final window in both
versions to keep the final suffix fixed. Every grid label
occurs once in either set of insertions. The two resulting
paths can therefore use the same vertices and ordered ends
in the blow-up. The base walk contributes the same colours
in both paths, and the insertions give at least $k(k-2)$ more
red edges in the first path. The order is bounded in terms
of $k$ alone.
\end{proof}

\section{Connecting and absorbing paths}\label{sec:completion-tools}

To use the exchanges in a spanning cycle, we need short
connections for their ends and an absorbing path for the
uncovered vertices. We first use grouping to establish the
degree threshold when $q\mid k$ and to obtain spanning paths
with prescribed ends at half overlap. We then prove the
short connection and absorption properties for $q\nmid k$,
$k=2q$, and $q=1$. Throughout this section $1\le\ell\le d<k$,
$q=k-\ell$, and $\tau=\tau_{k,d,\ell}$.

\subsection{Quotient graphs}

We use the grouping construction of Lang and
Sanhueza-Matamala~\cite[Theorem~1.6]{LooseHamiltonicity}
to pass the degree condition and colours to a quotient.
Allowing fixed blocks will let us prescribe the ends of a
spanning path at half overlap.

\begin{lemma}[Degree inheritance in a quotient]\label{lem:quotient-degree}
Let $p$ divide $k$, put $a=k/p\ge2$, and fix $1\le j<a$ and
$\varepsilon>0$. For every sufficiently large $k$-graph $H$
on $n$ vertices with $p\mid n$, there is a partition into
$p$-sets whose $a$-uniform quotient $G$ satisfies
\[
 \bar\delta_j(G)\ge\bar\delta_{pj}(H)-\varepsilon.
\]
Any fixed bounded number of disjoint prescribed $p$-sets can
be required to be blocks. The quotient has one vertex per
block and an edge whenever the union of its blocks is an edge
of $H$. Each quotient edge inherits the colour of this union
if $H$ is coloured.
\end{lemma}

\begin{proof}
Fix the prescribed blocks, then partition the remaining
vertices according to a uniform random permutation. Write
$m=n/p$. Condition on the vertices in any $j$ fixed block
positions and let $S$ be their union. A union of $a-j$
further unfixed blocks is a uniformly chosen $(k-pj)$-set in
the remaining ground set. The other prescribed blocks
exclude only a bounded number of vertices, each in at most
$\binom{n-pj-1}{k-pj-1}$ extensions of $S$. Hence the
expected number of extensions by these quotient blocks is
at least $(\bar\delta_{pj}(H)-o(1))\binom{m-j}{a-j}$.
Swapping two vertices changes this count by $O(m^{a-j-1})$,
since only extensions involving at least one of their blocks
can change. Exposing the permutation and applying
Azuma--Hoeffding gives failure probability $e^{-\Omega(n)}$
for the desired bound at the fixed positions. Take a union
bound over the choices of $j$ positions.
\end{proof}

When $p$ also divides $\ell$, a Hamilton $(\ell/p)$-cycle
in the quotient expands to a Hamilton $\ell$-cycle in $H$
by replacing each block by its vertices in order. The
colour counts are preserved.

If $q\mid k$, then $\tau_{k,d,\ell}\ge1/2$ for every $d$.
For the lower bound take $n$ divisible by $k$ and all
$k$-sets that meet an almost equal part of odd size evenly.
The relative minimum $d$-degree tends to $1/2$ for each
$d<k$. A Hamilton $\ell$-cycle would give a perfect matching
by taking every $k/q$th edge, which is impossible by parity.
For the upper bound with $d\ge\ell$, the relative degree of
each $\ell$-set is the average relative degree of its $d$-set
supersets, since each $k$-set through it contains
$\binom q{d-\ell}$ of these supersets.
Thus $\bar\delta_\ell(H)\ge\bar\delta_d(H)$, and we apply
Lemma~\ref{lem:quotient-degree} with $p=q$ and $j=k/q-1$.
A fixed margin above relative minimum $d$-degree $1/2$
gives a positive codegree margin above $1/2$ in the quotient.
For $k/q\ge3$, apply the tight-cycle theorem in~\cite{GGS}.
For $k/q=2$, apply Ore's Hamilton-connectedness
theorem~\cite{Ore} to the quotient graph. In the latter case
we can also prescribe two disjoint $q$-sets as blocks and
expand a spanning graph path between them. This yields a
spanning $q$-path with those ordered ends in any sufficiently
large host of order divisible by $q$ and relative minimum
$q$-degree above $1/2$ by a fixed margin.

\subsection{Connecting prescribed ends}
\label{subsec:connecting-prescribed}

To join the paths used later, we need connections between
prescribed ordered ends whose order is bounded in terms of
$k$ and $\ell$ alone.

\begin{lemma}[Short connections when $q\nmid k$]
\label{lem:nondivisible-connect}
Suppose $q\nmid k$. There is $D_1=D_1(k,\ell)$ such that the
following holds for every $\zeta>0$ and every sufficiently
large $n$. Let $H$ be an $n$-vertex $k$-graph with
$\bar\delta_d(H)\ge\zeta$, and assume moreover that
$\bar\delta_d(H)\ge2^{-q}+\zeta$ if $d=\ell$.
Then any two disjoint prescribed ordered $\ell$-sets are the
ends of an $\ell$-path in $H$ on at most $D_1$ vertices.
If $\ell=1$, the path can be chosen to have two edges.
\end{lemma}

The case $d>\ell$ is also covered by the connecting lemma
of Han, Sun and Wang~\cite[Lemma~9]{HSWHamilton}. We give
a common proof for $d>\ell$ and $d=\ell$.

\begin{proof}
We first find many vertices that extend each of two given
$\ell$-sets to an $(\ell+1)$-set of large degree. Choose
$1/n\ll\theta\ll\omega\ll\zeta,1/k$ and, for an $\ell$-set $S$, put
\[
 \Gamma(S)=\{x\in V(H)\setminus S:
                 d_H(S\cup\{x\})\ge\theta n^{q-1}\}.
\]
If $d>\ell$, averaging over the $d$-sets through each
$(\ell+1)$-set gives $\bar\delta_{\ell+1}(H)\ge\zeta$.
Thus $\Gamma(S)=V(H)\setminus S$ for every $S$.
If $d=\ell$, counting the extensions of $S$ that use a
vertex outside $\Gamma(S)$ gives
\[
 d_H(S)\le\binom{|\Gamma(S)|}{q}+\theta n^q.
\]
If $|\Gamma(S)|\le(1/2+\omega)n$, then the right-hand side,
divided by $\binom{n-\ell}{q}$, is at most
$(1/2+\omega)^q+q!\theta+o(1)<2^{-q}+\zeta$.
Hence in both cases $|\Gamma(S)|>(1/2+\omega)n$, so
$\Gamma(A)\cap\Gamma(B)$ has at least $2\omega n$ vertices
for any two $\ell$-sets $A,B$.

If $\ell=1$, let $x,y$ be the prescribed ends and choose
$z\in\Gamma(\{x\})\cap\Gamma(\{y\})$. Choose an edge through
$\{x,z\}$ avoiding $y$, then one through $\{y,z\}$ avoiding
all other vertices of the first edge. Each pair has at least
$\theta n^{k-2}$ extensions, so avoiding a bounded set is
possible for large $n$. These two edges give the required path.

Now let $\ell\ge2$ and let $S,T$ be the prescribed ordered ends.
Since $\bar\delta_\ell(H)\ge\zeta$, we can grow disjoint paths
of length $\lceil\ell/q\rceil+1$ from $S$ and from the reverse
of $T$. Their last edges avoid both prescribed ends. Join
their free end sets by a sequence of
$\ell$-sets obtained by replacing one vertex at a time.
For consecutive sets $A,B$, choose a fresh vertex
$x\in\Gamma(A)\cap\Gamma(B)$ and extend $A\cup\{x\}$ and
$B\cup\{x\}$ to edges using fresh vertices. These two edges
share at least $\ell$ vertices. Including the last edges of
the two rooted paths gives a chain of at most $2\ell+2$ edges
in which consecutive edges share at least $\ell$ vertices.

Each step that adds $j$ new vertices has at least a fixed
positive multiple of $n^j$ choices, even after excluding the
vertices used earlier. Thus the pattern has at least $cn^b$
realisations with $S,T$ fixed, where $b$ is the number of free
labels and $c>0$. Apply Lemma~\ref{lem:pattern-blowup} to
obtain a blow-up of the pattern and realise the two rooted
paths in it. For each consecutive pair of chain edges,
choose an ordered $\ell$-set from distinct common parts to
serve as their shared end. Use the free ends of the rooted
paths at the start and finish of the chain, reversing the
order at the finish. Choose the other shared ends disjointly
and outside the rooted paths.

For each chain edge, allocate $k\ell q+1$ vertices of every
part, including its two chosen ends. Take the parts large
enough to choose all other vertices disjointly and outside
the rooted paths. By K{\"u}hn,
Mycroft and Osthus~\cite[Proposition~3.1]{KMOell}, each
allocation has a spanning $\ell$-path between its chosen
ordered ends. Concatenate these paths with the two rooted
paths, reversing the second. The number and sizes of the
allocations depend only on $k,\ell$.
\end{proof}

For tight paths we use the following walk construction,
which also supplies the common walk in the proof of the
tight exchange lemma. A tight walk is a word of vertex
labels in which every $k$ consecutive labels form an edge.

\begin{lemma}[Tight walks through prescribed edges]
\label{lem:tight-walk}
Fix $k\ge3$, a positive integer $t$ and $\varepsilon>0$.
Let $H$ be a sufficiently large $n$-vertex $k$-graph with
$\bar\delta_{k-1}(H)\ge1/2+\varepsilon$. Given a list of $t$
ordered edges of $H$, there is a pattern extending their
union by $b$ free labels, with at least $cn^b$ injective
realisations fixing the prescribed vertices, for some
$c=c(k,t,\varepsilon)>0$. The pattern admits a tight walk
that visits the listed edges in sequence, each in its
prescribed order, and starts and ends with the first and
last ordered edges. Both the pattern size
and the walk length are bounded in terms of $k,t$.
The free labels may avoid any fixed bounded set.
\end{lemma}

\begin{proof}
Any two $(k-1)$-sets have a linear number of common
extension vertices. In an ordered window $Wuv$, with
$|W|=k-2$, choose a fresh common extension $x$ of the
sets underlying $Wu$ and $Wv$. Appending the labels
indicated over the arrows gives
\[
 Wuv\xrightarrow{W}uvW\xrightarrow{x}vWx
 \xrightarrow{u}Wxu\xrightarrow{W}xuW
 \xrightarrow{v}uWv\xrightarrow{u}Wvu.
\]
Each intermediate window has underlying edge $Wuv$, $Wux$
or $Wvx$. By rotating before and after this operation,
we can interchange any adjacent pair of labels.

To link two successive listed edges, take a $(k-1)$-subset
of each and pass from one subset to the other by
single-vertex replacements. For each consecutive pair
$A,B$ of subsets, take a fresh common extension $x$ and
use the edges $A\cup\{x\}$ and $B\cup\{x\}$. This gives
a chain of edges with consecutive intersections of size
$k-1$, omitting consecutive repetitions. For each chain edge
and each pair of its labels, choose a fresh witness for the
interchange above. Reorder each window so that its common labels with the
next edge are last, and append the new label. At each listed
edge, realise its prescribed order before continuing.
The chain lengths and the number of interchanges are bounded
in terms of $k,t$. Each fresh vertex can be chosen in a
linear number of ways, which gives the required pattern
and number of realisations.
\end{proof}

For $d=\ell$, the lower bound of Han and
Zhao~\cite[Theorem~1.5]{HZForbid} gives
\begin{equation}\label{eq:han-zhao-lower-bound}
 \tau_{k,\ell,\ell}\ge 2^{-q},
\end{equation}
since the largest sum of $q$ consecutive coefficients in
the $q$th binomial row is $2^q-1$.

\begin{lemma}[Short connections above the cycle threshold]
\label{lem:threshold-connect}
Suppose $q\nmid k$, $k=2q$ or $q=1$.
There is $D=D(k,\ell)$ such that, for every $\zeta>0$,
every sufficiently large $k$-graph $H$ with
$\bar\delta_d(H)\ge\tau+\zeta$ contains an $\ell$-path
on at most $D$ vertices between any two disjoint
prescribed ordered $\ell$-sets.
\end{lemma}

\begin{proof}
If $q\nmid k$, apply Lemma~\ref{lem:nondivisible-connect},
using~\eqref{eq:han-zhao-lower-bound} when $d=\ell$.

If $k=2q$, then $\tau=1/2$. Averaging the relative degrees
of the $d$-sets through each prescribed end, each end has
more than half of all $q$-sets as extensions for large $n$.
A common extension gives a two-edge $q$-path.

If $q=1$, then $d=k-1$ and $\tau=1/2$. Grow disjoint tight
paths of $k$ edges from the first ordered end and the reverse
of the second. Their last edges avoid the prescribed ends.
Apply Lemma~\ref{lem:tight-walk} to these edges, ordering
the first as it appears in its path and the second so that
its suffix is the reverse of its path's free end. Choose
the free labels outside the two rooted paths. The rooted
paths can be grown in a linear number of ways at each step.
There are only finitely many combined pattern shapes, so
one has at least $cn^b$ realisations with the prescribed
ends fixed, for some $c>0$ and $b$ free labels.
Apply Lemma~\ref{lem:pattern-blowup} to this pattern.
In the blow-up, realise the two rooted paths
and then realise the walk using the last edge of the first
path as its first window and the reverse of the second
path's free end as its suffix. Use fresh vertices from the
corresponding parts for all other positions of the walk.
Appending the reverse of the second path completes the
connection. Its order is bounded in terms of $k$ alone.
\end{proof}

\subsection{Building an absorbing path}

We use the short connections to join paths in absorbing
blocks. Each block must have spanning paths with the same
ordered ends before and after adding a $q$-set. We give the
spanning-path results first, then use them to choose and
join the blocks.

\begin{theorem}[{Alvarado, Kohayakawa, Lang, Mota and
Stagni~\cite[Theorem~9.3]{AKLMS}}]\label{thm:spanning-loose-path}
Fix $k\ge3$, $1\le d<k$ and $\zeta>0$. Every sufficiently
large $n$-vertex $k$-graph $H$ with $n\equiv1\pmod{k-1}$ and
$\delta_d(H)\ge(\tau_{k,d}+\zeta)\binom{n-d}{k-d}$
contains a spanning loose path between any two distinct
prescribed vertices.
\end{theorem}

When $q\nmid k$ and $\ell\ge2$, we choose the ends of each
absorbing block from an auxiliary $\ell$-graph $J$. The
same $J$ will work before and after a $q$-set is added.

\begin{lemma}[Admissible ends for two block sizes]\label{lem:admissible-ends}
Suppose $q\nmid k$ and $\ell\ge2$. Fix $\alpha>0$. For every
sufficiently large $s\equiv\ell\pmod q$ and then every
sufficiently large $n$, let $H$ be an $n$-vertex $k$-graph
with $\bar\delta_d(H)\ge\tau+\alpha$. There exists an
$\ell$-graph $J$ on $V(H)$ such that for $t\in\{s,s+q\}$ and
every prescribed set of at most $2k$ vertices, all but at
most a $1/t^2$ fraction of the $t$-sets containing the
prescribed set are good. A $t$-set $T$ is good if $J[T]$
has two disjoint edges and any two disjoint edges of $J[T]$,
with any prescribed orders, are the ends of a spanning
$\ell$-path in $H[T]$.
\end{lemma}

\begin{proof}
Choose a sufficiently large $s_1$ divisible by $q$. Let
$\mathcal P$ be the family of $s_1$-vertex $k$-graphs of
relative minimum $d$-degree at least $\tau+\alpha/2$.
We use the Hamilton $\ell$-framework of Lang and
Sanhueza-Matamala~\cite[Definition~2.1]{LooseHamiltonicity}
with $F(G)=G$. We verify its three conditions.

\textbf{Connectivity.}
Edges containing a fixed $\ell$-set are all in one
$\ell$-component. If $d>\ell$, the union of two $\ell$-sets
differing by one vertex extends to a $d$-set and hence to an
edge. If $d=\ell$, their families of edges lie in the same
component by the common-extension construction in
Lemma~\ref{lem:nondivisible-connect}. Single-vertex
replacements connect the graph of $\ell$-sets, so the whole
graph lies in one $\ell$-component.

\textbf{Space.}
Every $G\in\mathcal P$ has a Hamilton $\ell$-cycle by the
definition of $\tau$ and $q\mid s_1$. This gives the
perfect fractional cycle tiling.

\textbf{Consistency.}
If $G-x,G-y\in\mathcal P$, every $\ell$-set in their common
vertex set lies in an edge of each graph, since $d\ge\ell$
and both graphs have positive minimum $d$-degree; hence
their union is $\ell$-connected.

By Lemma~\ref{lem:inherit-degree}, all but a $1/s_1^2$
fraction of the $s_1$-sets through any prescribed $2k$-set
induce members of $\mathcal P$. Apply the
Hamilton-connectedness theorem~\cite[Theorem~2.13]{LooseHamiltonicity}
with $s_2=s$ and $s_3=s+q$. These sizes are both congruent
to $\ell$ modulo $q$, so the theorem supplies one $\ell$-graph
$J$ that works for the two sizes. The same exceptional
fraction bound for fewer than $2k$ prescribed vertices follows
by averaging over their extensions to a $2k$-set.
\end{proof}

The spanning-path results let us choose the ends of a
block before specifying the $q$-set it will absorb. We
now select disjoint blocks and join their paths.

\begin{lemma}[An absorbing path]\label{lem:ell-threshold-absorber}
Suppose $q\nmid k$, $k=2q$, or $q=1$. Fix $\alpha,\gamma>0$.
There exists $\beta>0$ such that every sufficiently large
$n$-vertex $k$-graph $H$ with
$\delta_d(H)\ge(\tau+\alpha)\binom{n-d}{k-d}$ contains an
$\ell$-path $P_0$ on at most $\gamma n$ vertices with
disjoint ordered ends and the following property. For
every $U\subseteq V(H)\setminus V(P_0)$ with
$|U|\le\beta n$ and $q\mid|U|$, there is an $\ell$-path on
$V(P_0)\cup U$ with the same ordered ends as $P_0$.
\end{lemma}

\begin{proof}
If $q=1$, then $d=k-1$ and $\tau=1/2$. The tight absorbing
lemma~\cite[Lemma~3.2]{GGS} gives the path after translating
the positive degree margin to the denominator $n$. Its ends
are disjoint because it can absorb a set of $2\ell$ vertices,
after which the first and last $\ell$ vertices occupy
disjoint positions.

\textbf{Choose blocks and fix their ends.}
In the other cases we choose a large constant
$s\equiv\ell\pmod q$ and a family $\mathcal B$ of $s$-sets,
each with a fixed spanning $\ell$-path. A block $B$ absorbs
a $q$-set $U$ if $B\cap U$ is empty and $H[B\cup U]$ has
a spanning path with the same ordered ends as the path
fixed in $B$. The required property is that at least half
the $s$-sets disjoint from each $U$ absorb it.

For $\ell=1$ and for $k=2q$, use the $s$-sets of relative
minimum $d$-degree at least $\tau+\alpha/2$. In the loose
case, Theorem~\ref{thm:spanning-loose-path} gives spanning
paths with arbitrary distinct ends. At half overlap,
Lemma~\ref{lem:quotient-degree} with two prescribed blocks
and Ore's theorem give spanning paths with arbitrary
disjoint $q$-sets as ends. Here $s\equiv0\pmod q$ and
$\tau=1/2$. In either case fix a path and its ends in every
eligible $B$. For a uniform $B$ disjoint from $U$, both
$B$ and $B\cup U$ have the required degree with probability
greater than $1/2$ by Lemma~\ref{lem:inherit-degree}. Use
the spanning path result on $B\cup U$ with the ends fixed in $B$.

For $q\nmid k$ and $\ell\ge2$, take $s$ and $J$ from
Lemma~\ref{lem:admissible-ends}. Use the good $s$-sets as
blocks, fixing two disjoint edges of $J[B]$ as ordered ends
in each block. For a uniform $B$ disjoint from $U$, $B\cup U$
fails to be good with probability at most $1/(s+q)^2$.
Also $B$ fails with probability at most $2/s^2$ for large
$n$, by conditioning an unconditioned $s$-set to avoid $U$.
Thus both sets are good with probability greater than $1/2$.
The ends chosen in $J[B]$ are still edges of the same $J$
on $B\cup U$, so goodness gives the required spanning path.

\textbf{Pack the blocks and join their paths.}
Retain each block independently with probability
$\xi n^{1-s}$, where $\xi>0$ is fixed and sufficiently
small. For every $q$-set $U$, the expected number of its
retained absorbing blocks is at least
$\frac12\binom{n-q}s\xi n^{1-s}$. Chernoff's inequality and
a union bound show that, with probability $1-o(1)$, every
$U$ has at least $c_s\xi n$ such blocks, and at most $2\xi n$
blocks are retained in total. There are at most
$n\binom{n-1}{s-1}^2$ intersecting pairs before sampling,
so the expected number retained is at most $\xi^2n$.
We may fix a sample with the two preceding properties and
at most $2\xi^2n$ intersecting pairs. Deleting at most one
block per such pair leaves disjoint blocks and at least
$c_s\xi n/2$ choices for each $U$.

Join the fixed block paths by Lemma~\ref{lem:threshold-connect},
reserving all other block vertices and the interiors of the
earlier joins at each step. At most $2(s+D)\xi n$ vertices are
set aside, each costing at most $\binom{n-d-1}{k-d-1}$
extensions of a surviving $d$-set. Taking $\xi$ small
keeps the relative minimum $d$-degree at least $\tau+\alpha/2$
and gives a joined path $P_0$ on at most $\gamma n$ vertices.

\textbf{Absorb a leftover set.}
Partition any eligible $U$ of size at most $\beta n$ into
$q$-sets. For sufficiently small $\beta$, assign them distinct
absorbing blocks greedily using the $c_s\xi n/2$ choices for
each $q$-set. Replace each assigned block by its enlarged
spanning path. The ends of each block path agree in the two
versions, so the joins and the two ends of $P_0$ are preserved.
\end{proof}
\section{Proof of the main theorem}
\label{sec:low-overlap}

We first show how to extend a prescribed short $\ell$-path
to a Hamilton $\ell$-cycle. We combine this completion step
with the exchange alternative to prove
Proposition~\ref{prop:main-reduction}. In
Section~\ref{sec:general-proof}, we use the proposition to
prove Theorem~\ref{thm:ell-d-degree}.

\subsection{Completing a prescribed path}

Fix the parameters of Proposition~\ref{prop:main-reduction} and
$\alpha>0$ with $\tau+\alpha\le1$. Put $r=k-d$ and
$\gamma=\alpha/(32k)$. For a $d$-set $S$, let
$N_H(S)=\{e\setminus S:S\subseteq e\in E(H)\}$. If
$\bar\delta_d(H)\ge\tau+\alpha$ and $|Z|\le3\gamma n$, then
for large $n$,
\begin{equation}\label{eq:ell-d-deletion}
	\left|N_H(S)\cap\binom{V(H)\setminus Z}{r}\right|
	\ge(\tau+3\alpha/4)\binom{n-d}r.
\end{equation}
Indeed, at most $|Z|\binom{n-d-1}{r-1}$ extensions meet $Z$,
and $r|Z|/(n-d)\le\alpha/4$. This holds even if $S$ meets $Z$;
for $d$-sets disjoint from $Z$ it gives
$\bar\delta_d(H-Z)\ge\tau+3\alpha/4$.

\begin{lemma}[Completing a prescribed path]\label{lem:complete-path}
	Assume the connection and absorption hypotheses of
	Proposition~\ref{prop:main-reduction}. There exists $\lambda>0$
	such that the following holds for all sufficiently large $n$
	with $q\mid n$. Let $H$ be a red--blue $k$-graph on $n$
	vertices with $\bar\delta_d(H)\ge\tau+\alpha$. Every $\ell$-path
	$P$ on at most $\gamma n$ vertices with disjoint ordered ends
	extends to a Hamilton $\ell$-cycle. We allow $P$ to be empty.
	If $H-V(P)$ has at most $\lambda n^k$ blue edges, the cycle
	can be chosen with at least $2n/(3q)$ red edges.
\end{lemma}

\begin{proof}
	Put $X=V(P)$, or $X=\varnothing$ if $P$ is empty.
	
	Firstly, we reserve an absorber and a reservoir.
	By \eqref{eq:ell-d-deletion}, the absorption hypothesis
	applies to $H-X$ with margin $\alpha/2$. It gives an
	absorbing path $P_0$ on at most $\gamma n$ vertices and,
	since $|V(H-X)|\ge n/2$, a constant $0<\beta\le1/10$ such
	that $P_0$ absorbs any set of size at most $\beta n$ outside
	$X\cup V(P_0)$ whose size is divisible by $q$.
	
	Put $\rho=\min\{\gamma,\beta/8\}$ and $b=\alpha/(16k)$.
	Choose a uniform $\lfloor\rho n\rfloor$-set $R$ outside
	$X\cup V(P_0)$. By \eqref{eq:ell-d-deletion}, the extension
	density of each $d$-set in the sampling ground set is at least
	$\tau+2\alpha/3$ for large $n$. By
	\eqref{eq:sampling-concentration} and a union bound, we can
	choose $R$ so that for every $d$-set $S$,
	\[
	\left|N_H(S)\cap\binom Rr\right|
	\ge(\tau+\alpha/2)\binom{|R|}r.
	\]
	Deleting at most $b|R|$ reservoir vertices removes at most
	$b|R|\binom{|R|}{r-1}\le(\alpha/8)\binom{|R|}r$ extensions
	of each $S$. Adding two prescribed ends outside the reservoir
	enlarges the denominator by a factor of at most
	$1+O(1/|R|)$. Thus the unused reservoir together with these
	ends still has relative minimum $d$-degree at least
	$\tau+\alpha/4$, so the connection hypothesis gives a join
	on at most $D$ vertices.
	
	Secondly, we cover the remainder by paths.
	Let $G=H-(X\cup V(P_0)\cup R)$ and $N=|V(G)|$.
	Then $N\ge3n/4$ and $\bar\delta_d(G)\ge\tau+\alpha/2$.
	Put $h=\lceil\ell/q\rceil$ and choose a large fixed multiple
	$M$ of $q$ with $D/M<b\rho/2$ and $hq/M\le\beta/8$.
	Partition $V(G)$ uniformly into $M$-sets and a remainder
	of size less than $M$. By Lemma~\ref{lem:inherit-degree},
	a full block fails the bound $\tau+\alpha/4$ on relative
	minimum $d$-degree with probability at most $\beta/8$.
	If $H-X$ has at most $\lambda n^k$ blue edges, also discard
	a block containing a blue edge, an event of probability
	at most $\lambda n^k\binom Mk/\binom Nk\le\lambda(2M)^k$.
	Choose $\lambda$ so that this is at most $\beta/8$. By
	expectation, some partition has at most $\beta n/4$ vertices
	in discarded full blocks.

	Every retained block contains a Hamilton $\ell$-cycle.
	Keep $M/q-h$ consecutive edges from each to obtain a path
	with disjoint ends, omitting $hq-\ell<q$ vertices per block.
	When blue is sparse, all these edges are red, and together
	they number at least
	\[
	\frac{N-\beta n/4-M}{q}-\frac{hn}{M}
	\ge\frac{N-\beta n/2}{q}\ge\frac{2n}{3q}.
	\]
	Here $M+hqn/M\le\beta n/4$ for large $n$.
	
Finally ,we join he block paths and absorb the remainder.
To do this, we connect the block paths $P_0$ and $P$ (if present) in cyclic
	order through $R$. The at most $2+n/M$ joins use fewer than
	$b|R|$ reservoir vertices by the choice of $M$. The resulting
	cycle leaves at most $|R|+\beta n/4+M+qn/M<\beta n$ vertices
	uncovered. Both $n$ and the cycle order are divisible by $q$,
	so $P_0$ absorbs the remainder without changing the block paths.
\end{proof}

\subsection{Proof of the reduction}

\begin{proof}[Proof of Proposition~\ref{prop:main-reduction}]
	Let $H$ satisfy the hypotheses of Theorem~\ref{thm:ell-d-degree}
	and take $\lambda$ from Lemma~\ref{lem:complete-path}. Set
	$m=\lfloor\gamma n/(s_0+D)\rfloor$ and greedily choose up to
	$m$ disjoint exchanges of order at most $s_0$.
	Join the versions with more red edges into a path $P$.
	For each join reserve the other exchange vertices and the
	interiors of earlier joins. The total reserved order is at
	most $(s_0+D)m\le\gamma n$, so
	\eqref{eq:ell-d-deletion} gives the required degree for every
	join. Thus $X=V(P)$ has size at most $\gamma n$; take $P$
	empty if no exchange was found.
	
	\emph{Case 1: the search reaches $m$ exchanges.}
	Complete $P$ by Lemma~\ref{lem:complete-path}. Switching
	all $m$ exchange segments keeps the vertices and ordered
	ends of each segment and changes the red count by at least
	$m$. One of the two cycles therefore has at least
	\[
	\frac{n}{2q}+\frac m2\ge
	\frac{n}{2q}+\frac{\alpha n}{128k(s_0+D)}
	\]
	edges of one colour for large $n$.
	
	\emph{Case 2: the search stops early.}
	Since $X$ contains the selected exchanges, $H-X$ has no
	exchange on at most $s_0$ vertices. Its relative minimum
	$d$-degree is at least $\tau+\alpha/2$ by
	\eqref{eq:ell-d-deletion}. By the exchange hypothesis one
	colour, say blue, has at most $\lambda n^k$ edges in $H-X$.
	Lemma~\ref{lem:complete-path} gives a cycle with at least
	$2n/(3q)$ red edges.
	
	As $\alpha\le1$, both cases give the result with
	$c_{k,\ell}=1/(128k(s_0+D))$.
\end{proof}

\subsection{\texorpdfstring{Proof of Theorem~\ref{thm:ell-d-degree}}{Proof of Theorem 1.1}}
\label{sec:general-proof}

\begin{proof}
	Write $q=k-\ell$. For $q\nmid k$, $k=2q$, and $q=1$,
	Lemmas~\ref{lem:threshold-connect} and~\ref{lem:ell-threshold-absorber}
	give the connections and absorption in
	Proposition~\ref{prop:main-reduction}. To verify the exchange
	alternative, consider the three cases.
	\begin{itemize}
		\item If $q\nmid k$, use Lemmas~\ref{lem:ell-gadget}
		and~\ref{cor:sparse-colour}, with
		\eqref{eq:han-zhao-lower-bound} when $d=\ell$.
		\item If $k=2q$, then $\tau=1/2$ and
		$\bar\delta_q(H)\ge\bar\delta_d(H)$. Apply
		Lemma~\ref{lem:half-exchange}; in its second outcome all edges
		of one colour meet one vertex, so there are $O(n^{k-1})$
		such edges.
		\item If $q=1$, apply Lemma~\ref{lem:tight-exchange},
		since $d=k-1$ and $\tau=1/2$.
	\end{itemize}
	Proposition~\ref{prop:main-reduction} proves the theorem
	in these three cases.
	
	In the remaining case, $q\mid k$, $q>1$ and $a=k/q\ge3$.
	By Section~\ref{sec:completion-tools}, $\tau=1/2$.
	Apply Lemma~\ref{lem:quotient-degree} with $p=q$ and
	$j=a-1$ to $\bar\delta_\ell(H)\ge1/2+\alpha$.
	The resulting red--blue $a$-graph has $n/q$ vertices and
	relative minimum codegree at least $1/2+\alpha/2$.
	Since $\ell/q=a-1$, the tight case just proved gives a
	cycle with at least $n/(2q)+c_{a,a-1}\alpha n/(2q)$ edges of
	one colour. Expanding the blocks preserves this count and
	gives the required Hamilton $\ell$-cycle with
	$c_{k,\ell}=c_{a,a-1}/(2q)$. This proves Theorem~\ref{thm:ell-d-degree}.
\end{proof}

\subsection{Sharpness at half overlap}

For $k=4$, $\ell=2$ and $d\in\{2,3\}$, the linear
dependence on $\alpha$ in Theorem~\ref{thm:ell-d-degree}
is sharp. We show this by adding edges through a small
vertex set, which raises the minimum degree while keeping
the colour discrepancy of every Hamilton $2$-cycle small.

Split an even number $n$ of vertices equally into $A$ and
$B$. For small fixed $\alpha>0$, choose a set $Z$ of size
$2\lceil2\alpha n\rceil$ with equally many vertices in $A$
and $B$. Let $H$ contain every $4$-set meeting $Z$ and every
$4$-set outside $Z$ meeting $A$ in one or three vertices.
Colour the latter edges red if they meet $A$ once and blue
if they meet $A$ three times. Colour the edges meeting $Z$
arbitrarily.

\textbf{Degree.}
A $d$-set meeting $Z$ has full degree. For a $d$-set $S$
outside $Z$, the missing extensions are the $(4-d)$-sets
outside $S\cup Z$ that give even intersection with $A$.
Since the two parts outside $S\cup Z$ differ in size by at
most $d$ and $4-d\in\{1,2\}$, these account for a
$1/2+O(n^{-1})$ proportion of the extensions outside $Z$.
Thus
\[
\bar\delta_d(H)
=1-\frac12\left(1-\frac{|Z|}{n}\right)^{4-d}+O(n^{-1}).
\]
Since $4-d\ge1$ and $|Z|\ge4\alpha n$, the main term is
at least $1/2+2\alpha$. Hence $\bar\delta_d(H)\ge1/2+\alpha$
for sufficiently large $n$.

\textbf{Discrepancy.}
Let $C$ be any Hamilton $2$-cycle in $H$. It has $n/2$
edges, and each vertex lies in exactly two of them. Hence
\[
\sum_{e\in E(C)}(2-|e\cap A|)
=n-2|A|=0.
\]
For every edge avoiding $Z$, we have $c(e)=2-|e\cap A|$.
On an edge meeting $Z$, these quantities differ by at
most $3$. Since at most $2|Z|$ edges of $C$ meet $Z$, we have
$ |c(C)|\le 6|Z|=O(\alpha n). $
Thus every Hamilton $2$-cycle has at most $n/4+O(\alpha n)$
edges of either colour, as required.

\section{A threshold separation for Hamilton 2-cycles}
\label{sec:vertex-degree4}

We prove Proposition~\ref{prop:vertex-degree-separation}.
The lower bounds come from explicit constructions. For the
uncoloured upper bound, we use the graph on pairs to find a
spanning $2$-path in each piece of a cyclic blow-up cover.
We then join these paths along prescribed end pairs.

Throughout the section, we view a $2$-path in a $4$-graph
as a sequence of disjoint pairs whose successive unions are
edges. For a $2$-cycle the sequence is cyclic, so every
vertex lies in exactly two cycle edges.

\subsection{The two lower bounds}
\leavevmode\par
\noindent\hspace*{\parindent}\textbf{Uncoloured.} 
For $4\mid n$, take all $4$-sets meeting a fixed set of
$n/4-1$ vertices. There is no perfect matching, whereas
the alternating edges of a Hamilton $2$-cycle form a
perfect matching. The relative minimum vertex degree tends
to $1-(3/4)^3=37/64$, so $\tau_{4,1,2}\ge37/64$.

\textbf{Red--blue.}
We use the perfect matching construction of H{\`a}n
et al.~\cite{HLM}. For $8\mid n$, partition the vertices
into $A,B$ with $|A|=3n/8$. Include all $4$-sets meeting
$A$ once as red edges and all $4$-sets meeting $A$ twice
as blue edges. A vertex in $A$ extends with zero or one
further vertex of $A$, and a vertex in $B$ extends with
one or two. As $n\to\infty$, the relative degrees of vertices in $A$
and $B$ tend, respectively, to
\[
\left(\frac58\right)^3+3\cdot\frac38\left(\frac58\right)^2
=\frac{175}{256}
\qquad\text{and}\qquad
3\cdot\frac38\cdot\frac58=\frac{45}{64}.
\]
Since $175/256<45/64$, we have
$\bar\delta_1(H)=175/256+o(1)$.

For a Hamilton $2$-cycle, arrange the vertices in a cyclic
sequence of pairs whose numbers of vertices in $A$ repeat
$0,1,1,1$. This uses exactly $3n/8$ vertices of $A$, and
every successive union meets $A$ in one or two vertices.
For any Hamilton $2$-cycle $C$ in this graph, a blue edge
contributes one more incidence with $A$ than a red edge.
Since each vertex of $A$ lies in two cycle edges,
\[
e_B(C)=\sum_{e\in E(C)}(|e\cap A|-1)
=2|A|-\frac n2=\frac n4.
\]
Thus every such cycle is colour-balanced, and
$\tau^{\mathrm{RB}}_{4,1,2}\ge175/256$.

\subsection{The large component of the graph on pairs}

For a $4$-graph $R$, let $\Gamma(R)$ be the graph on
$\binom{V(R)}2$ in which two disjoint pairs are adjacent
if their union is an edge of $R$. For a component $C$ of
$\Gamma(R)$, let $R_C$ be the spanning subgraph of $R$
whose edges are the unions of adjacent pairs in $C$.
We need three properties of the largest component:
it contains pairs of large degree, it contains an odd
cycle, and $R_C$ retains enough edges for a perfect matching.

\begin{lemma}\label{lem:large-pair-component}
	Let $R$ be a sufficiently large $4$-graph on $s$ vertices
	with $\bar\delta_1(R)\ge3/5$, and let $C$ be the largest
	component of $\Gamma(R)$. Then $C$ is non-bipartite, has
	more than $0.722\binom s2$ vertices, and contains every
	pair $P$ with $d_R(P)>\frac7{25}\binom{s-2}2$. Moreover,
	$ \bar\delta_1(R_C)\ge7/12>37/64. $
\end{lemma}

\begin{proof}
	Put $M=\binom s2$ and $u=|V(C)|/M$. Since
	$e(\Gamma(R))=3e(R)$ and $e(R)\ge\frac35\binom s4$, we have
$2e(\Gamma(R))/M^2\ge3/5-o(1).$
	Hence $u>1/2$, since every vertex has degree less than
	$uM$. The density is at most $u^2+(1-u)^2$, so
	$u>0.722$ for large $s$, since $0.722^2+0.278^2<3/5$.
	If $C$ were bipartite, the density would be at most
	$u^2/2+(1-u)^2\le1/2$. Finally, a pair outside $C$ has
	degree at most $0.278M<\frac7{25}\binom{s-2}2$ for large
	$s$, which gives the assertion about pairs of large degree.
	
	Fix a vertex $v$ and let $B$ consist of the vertices
	$w\ne v$ with $\{v,w\}\notin V(C)$. Put $x=|B|/(s-1)$
	and $N=\binom{s-1}3$. Write $D=d_R(v)/N$ and
	$L=(d_R(v)-d_{R_C}(v))/N$. Averaging over the pairs
	through $v$ gives
	\[
	\frac35\le D
	\le (1-x)+\frac7{25}x,
	\]
	so $x\le5/9$.
	
	Every edge lost at $v$ uses three vertices of $B$:
	if it had a pair through $v$ in $C$, the complementary
	pair would be adjacent to it in $C$. Thus $L\le x^3$.
	Count incidences of the edges through $v$ with vertices
	of $B$. A lost edge contributes three, and every other
	edge meeting $B$ contributes at least one. Edges avoiding
	$B$ contribute at most $(1-x)^3N$ to the degree of $v$.
	Consequently
	\[
	D+2L\le (1-x)^3+\frac{\sum_{w\in B}d_R(\{v,w\})}{N}
	\le (1-x)^3+\frac{21}{25}x.
	\]
	If $x\le1/4$, then $L\le1/64$. Otherwise,
	$x\in[1/4,3/5]$, where the convex function on the
	right is at most $19/30$ by its endpoint values. As
	$D\ge3/5$, we obtain $L\le1/60$ in either case. Hence
	$D-L\ge3/5-1/60=7/12$, as required.
\end{proof}

\subsection{Spanning paths in one blow-up}

\begin{lemma}\label{lem:spanning-pair-path}
	Let $G$ be a blow-up of a $4$-graph $R$ and suppose
	$|V(G)|$ is even. Its cluster sizes are between
	$(1-\eta)m$ and $(1+\eta)m$, apart from at most one
	singleton cluster. Let $R_0$ be
	obtained from $R$ by deleting the singleton label if there
	is one. Suppose $\bar\delta_1(R),\bar\delta_1(R_0)\ge3/5$,
	and let $C$ be the largest component of $\Gamma(R_0)$.
	If $|R_0|$ is sufficiently large, $\eta$ sufficiently
	small and $m$ sufficiently large in terms of $|R|$,
	then any two disjoint pairs of $G$ whose labels lie in
	$C$ can be joined by a spanning $2$-path.
\end{lemma}

\begin{proof}
	First choose the sequence of pair labels for a short path
	with the prescribed ends. Start with a closed walk in
	$C$ from the first end label that visits every pair in
	$C$, then walk to the second end label. In particular,
	every pair in $C$ is visited before the final position.
	We may choose a walk of length bounded in terms of $|R|$.
	
	If there is a singleton label $a$, some edge through $a$
	contains a pair $P$ in $C$. Indeed, the proportion of triples
	on $V(R_0)$ containing no pair in $C$ is at most the proportion
	of pairs outside $C$, which is less than $0.278$, while the
	link of $a$ has density at least $3/5$. Write this edge as $P\cup Q$
	with $a\in Q$ and insert the detour $P,Q,P$ at a non-final
	visit to $P$. This uses the singleton label once.
	
	If necessary, insert an odd closed walk in $C$ at the
	first label so that the number of visits is congruent to
	$|V(G)|/2$ modulo $2$. Such a walk exists by
	Lemma~\ref{lem:large-pair-component}. Realise the label
	sequence using fresh vertices in the indicated clusters,
	using the two prescribed pairs at its ends. The remaining
	number of vertices is then divisible by $4$.
	
	Put $s=|R_0|$. The walk uses only a bounded number of
	vertices, so for large $m$ it removes at most $m/s$ from
	each cluster of $R_0$. On the unused vertices take the
	blow-up $G'$ of $(R_0)_C$. Each reduced edge through a
	label contributes the product of the other three cluster
	sizes to the degree of each vertex of that label. Since
	these sizes lie between $(1-\eta-1/s)m$ and $(1+\eta)m$,
	Lemma~\ref{lem:large-pair-component} gives
	\[
	\bar\delta_1(G')\ge\frac7{12}\bigl(1-O(\eta+1/s)\bigr)
	>\frac{37}{64}.
	\]
	Khan's theorem~\cite{Khan4} gives a perfect matching in $G'$.
	
	Partition each matching edge into pairs with labels $P,Q$
	adjacent in $C$. At a non-final visit to $P$ in the path,
	insert the two matching pairs in the order $Q,P$. Both
	steps use the reduced edge $PQ$, and the original next
	step is available from the new pair labelled $P$.
	The matching edges are disjoint, so inserting them all
	gives a spanning $2$-path with the prescribed ends.
\end{proof}

\subsection{The uncoloured upper bound}

Fix $\alpha>0$ and let $H$ be a sufficiently large $4$-graph
of even order $n$ with $\bar\delta_1(H)\ge3/5+\alpha$.
We find a cyclic cover whose pieces can be joined using
Lemma~\ref{lem:spanning-pair-path}.

\textbf{Find a cyclic blow-up cover.}
Mark a pair $P$ if $d_H(P)\ge\frac13\binom{n-2}{2}$.
If a fraction $x$ of all pairs are marked, averaging
relative pair degrees gives $3/5\le x+(1-x)/3$, so $x\ge2/5$.

Apply Lang and Sanhueza-Matamala's blow-up cover
proposition~\cite[Proposition~4.12]{LooseHamiltonicity}
to the hypergraph of $4$-edges and marked pairs. We require
each reduced graph $R$ on $s$ vertices to have
\begin{enumerate}
	\item[\textup{(i)}] $\bar\delta_1(R)\ge3/5+\alpha/2$;
	\item[\textup{(ii)}] two disjoint marked pairs;
	\item[\textup{(iii)}] $d_R(P)\ge\frac3{10}\binom{s-2}{2}$
	for every marked pair $P$.
\end{enumerate}

For a uniform $s$-set containing a fixed bounded set,
Lemma~\ref{lem:inherit-degree} gives (i), while
\eqref{eq:sampling-concentration} gives a positive density
of marked pairs and hence (ii). For (iii), condition on
the two positions of a sampled marked pair and apply the
same estimate to its link. A union bound gives failure
probability $e^{-\Omega(s)}$. For sufficiently large $s_1$
and then $s_2\gg s_1$, this is at most $1/s_i^2$ for a
sample of size $s_i$, with one prescribed vertex for $s_1$
and $2s_1-2$ prescribed vertices for $s_2$.

With $1/s_2\gg\eta\gg1/m_2\gg1/m_1\gg1/n$, the
proposition with balance parameter $\eta/2$ gives a cyclic cover of the form 
\[
U_1,W_1,U_2,W_2,\ldots,U_t,W_t.
\]
Each main piece $U_i$ has one singleton and other clusters
of size $(1\pm\eta/2)m_1$. Each connecting piece $W_i$
has clusters of size $m_2$. It meets each nonsingleton
cluster of $U_i$ and $U_{i+1}$ in one of its own clusters,
with indices taken cyclically. These are the only
intersections. In each piece the crossing $4$-edges
and marked pairs are exactly those of the reduced blow-up.

\textbf{Choose common end pairs.}
For each intersection between a main piece and a connecting
piece, take a marked pair of labels in the main piece
avoiding its singleton; this exists by (ii). Choose one
vertex of each label in the intersection. The pair crosses
clusters on both sides and is marked in both reduced graphs.
These end pairs are disjoint.

On either side, let $R_0$ be the reduced $4$-graph with
its singleton label deleted if necessary. For large $s_1$
and $s_2$, (i) and (iii) give $\bar\delta_1(R_0)\ge3/5$
and relative degree at least $3/10-o(1)>7/25$ for each end pair.
Lemma~\ref{lem:large-pair-component} therefore places its
label in the largest component of $\Gamma(R_0)$.

\textbf{Adjust parity and join the paths.}
Initially assign all intersection vertices to the
connecting pieces. Process the pieces in the displayed
order, leaving the last for the end. If the current piece
has odd order, move one vertex not in the chosen end pair
from the connecting piece to the main piece at the
intersection with the next piece. This toggles both
parities and leaves the earlier pieces unchanged. At the
end the last piece also has even order, since $n$ is even.

Now include each chosen end pair in both of its pieces.
This preserves even order, and consecutive pieces now
intersect exactly in their chosen end pair. Each main
cluster has lost at most $2m_2$ vertices and each connecting
piece at most two, so all nonsingleton cluster sizes are
still within the bounds of Lemma~\ref{lem:spanning-pair-path}.
Apply that lemma in each piece, then concatenate the
spanning paths, identifying the two copies of each shared
end pair. The resulting cyclic sequence of pairs spans $H$,
proving $\tau_{4,1,2}\le3/5$.

\subsection{Consequences for smaller degrees}

For integers $p,d$ with $p\ge1$ and $p\le d<2p$, we have
\[
\tau_{3p,d,2p}\le5/9,\qquad
\tau^{\mathrm{RB}}_{3p,d,2p}\le3/4,\qquad
\tau_{4p,d,2p}\le3/5.
\]
Since $\bar\delta_p(H)\ge\bar\delta_d(H)$,
Lemma~\ref{lem:quotient-degree} with $j=1$ transfers any
fixed degree surplus to the quotient by $p$-sets. The
first two bounds use the uncoloured and red--blue tight
cycle thresholds in the quotient $3$-graph~\cite{RRRSS,BCHM}.
The third uses Proposition~\ref{prop:vertex-degree-separation}
in the quotient $4$-graph, which has even order when
$2p\mid n$. Expanding the quotient cycles gives the bounds.

For $d<\ell$, deleting all edges through a fixed $\ell$-set
from the complete $k$-graph rules out that set as an end.
The relative minimum $d$-degree is still $1-o(1)$, since
each $d$-set loses at most $\binom{n-\ell}{k-\ell}$
extensions. The strict separations for $(k,d,\ell)=(3,1,2)$
and $(4,1,2)$ show that threshold equality can also fail
in this range.

\section{Concluding remarks}\label{sec:concluding-remarks}
\textbf{Extension to more colours.}
Theorem~\ref{thm:ell-d-degree} can be extended to any fixed number
$t\ge2$ of colours. Under the same degree and divisibility
assumptions, every $t$-edge-coloured $k$-graph $H$ contains
a Hamilton $\ell$-cycle with at least
$\frac{n}{t(k-\ell)}+c_{k,\ell,t}\alpha n$
edges of one colour, where $c_{k,\ell,t}>0$ depends only on
$k,\ell,t$.

In the cases covered directly by Proposition~\ref{prop:main-reduction},
call a largest colour class red and merge the rest into blue.
Use the same packing with vertex budget $\alpha n/(32kt)$ and
target $m=\lfloor\alpha n/(32kt(s_0+D))\rfloor$.
If the target is reached, switching the exchanges gives two
cycles whose red counts differ by at least $m$. One count is
therefore at distance at least $m/2$ from $L/t$. A red excess
suffices, and a red deficit gives at least $L/t+m/(2(t-1))$
edges of some other original colour by averaging.

If the packing stops early, at least
$(31\alpha/(32t))\binom{n}{k}$ red edges remain, since red starts
with at least $(\alpha/t)\binom{n}{k}$ edges and each deleted
vertex costs at most $\binom{n-1}{k-1}$ edges. By
\eqref{eq:ell-d-deletion}, the exchange alternative applies and
forces blue to be sparse for sufficiently small $\lambda$.
Lemma~\ref{lem:complete-path} then gives at least $2L/3$ red
edges on a Hamilton $\ell$-cycle.

In the remaining divisible case, use the quotient from
Section~\ref{sec:general-proof}, retaining the original
colours. Apply the tight-cycle case with degree surplus
$\alpha/2$ and expand the quotient cycle. The lower bound
follows by forgetting the colours, so the asymptotic
threshold is $\tau_{k,d,\ell}$ for every fixed $t$.
Taking $\ell=1$ and $d=k-1$ answers the loose-cycle codegree
question of Gishboliner, Glock and Sgueglia~\cite[Section~8]{GGS}
for every fixed number of colours.
\section*{Acknowledgments}

The author thanks Guanghui Wang for helpful discussions.
This work was supported by Natural Science Foundation of
China (12601674), Natural Science Foundation of Shandong
Province (ZR2026QC0057) and Qingdao Natural Science
Foundation (26-1-1-68-zyyd-jch).

\section*{Statement of AI use}

The author  developed the proof method and completed
the proof for loose Hamilton cycles. In exploring an extension to
Hamilton \(\ell\)-cycles, the author used ChatGPT-6 to assist
with preliminary checks of whether the same method could be applied
in the more general setting.
The author subsequently carried out the main mathematical development
of the extension and completed the proof. ChatGPT also assisted with
editing the language and presentation of the manuscript.

\bibliographystyle{abbrv}
\bibliography{colour-biased-HC}
\end{document}